\documentclass{amsart}
\usepackage{hyperref}
\usepackage{enumerate}

 \newtheorem{Theorem}{Theorem}
 \newtheorem{Lemma}{Lemma}
 
\newtheorem{Proposition}{Proposition}

\theoremstyle{definition}

 \newcommand{\T}{\mathbb T}

 \newcommand{\R}{\mathbb R}
 
 \newcommand{\cH}{\mathcal H}
 
 \newcommand{\cO}{\mathcal O}

 \newcommand{\fui}{\varphi}
 \newcommand{\ep}{\varepsilon}

 \newcommand{\de}{\delta}
 \newcommand{\lam}{\lambda}
\newcommand{\om}{\omega}

\newcommand{\De}{\Delta}
 \newcommand{\te}{\theta}

 \newcommand{\rip}{\rangle}
 \newcommand{\lip}{\langle}

\newcommand{\entre}{\setminus}

\newcommand{\diag}{\operatorname{diag}}

\newcommand{\la}{\lambda}
\begin{document}
\title{On the vanishing viscosity for mechanical Hamilton Jacobi equation}
\author [R.  Iturriaga,]{Renato Iturriaga}
\address{Cimat, Valenciana Guanajuato 36000, M\'exico}
\email{renato@cimat.mx}
\author [H. S\'anchez Morgado]{ H\'ector S\'anchez Morgado}
\address{Instituto de Matem\'aticas, UNAM. Ciudad Universitaria C. P. 04510, Cd. de M\'exico, M\'exico.}
\email{hector@math.unam.mx}
\maketitle

\begin{abstract}
We present a result on the convergence of solutions of the viscous
Hamilton-Jacobi equation for mechanical Hamiltonians on $\T^d$.
The proof is based on results in semiclassical analysis
from the 80's, so it could have been proved since then.
\end{abstract}

\maketitle

\section{Introduction and statement of the result}

In 1996, Jauslin, Kreiss, and Moser \cite{JKM}, studied the one-dimensional Burgers equation
under periodic boundary conditions.

\begin{equation}
\label{InviscidBu}
vv_x =- V^{\prime}(x)
\end{equation}

They employed  the vanishing viscosity
method to select the physical solution.

\begin{equation}
\label{ViscousB}
v^\epsilon v^\epsilon _x -\epsilon v^\epsilon_{xx} =- V^{\prime}(x)
\end{equation}

They proved the existence of the limit by assuming that the potential, $V$ possesses a finite number of
non-degenerate minima, with a unique minimizer of $ \sqrt{V^{\prime\prime}}$ among them.

This result can be reformulated within the framework of the Hamilton-Jacobi equation and Aubry-Mather theory. Given a Hamiltonian $H(x,p)$, the Hamilton Jacobi equation is given by

\begin{equation}
\label{InviscidHJ}
H(x, \phi_x) = c
\end{equation}

Generally speaking there are no classical solutions, and there is only one $c$ such that there are viscosity solutions.

In this context, the number of solutions corresponds to the number of Aubry classes, which are expressed via
the Peierls barrier, $h(\cdot, \cdot)$.
More precisely, assigning a value  $v_j$ to a point $x_j$ in each
Aubry class, then if $v_j-v_k \le h(x_j, x_k) $ there is a unique solution of the Hamilton Jacobi equation with $u(x_j)=v_j$ given by

$$\phi(x) = \min_j  v_j+ h(x_j, x) $$

See \cite{Fathi}, \cite{Contreras}

For a mechanical system
$$H(x,p) = \frac{p^2}{2}+V(x)$$

The derivatives of solutions $\phi $ of \ref{InviscidHJ} are solutions of \ref{InviscidBu}.
Moreover the same relation holds for  solutions $\phi^\epsilon$ of

\begin{equation}
\label{viscousHJ}
H(x, \phi_x) = c(\epsilon) + \phi_{xx}
\end{equation}

Indeed,  if $\phi^\epsilon$ is a solution of  \ref{viscousHJ} then $u^\epsilon=\phi^\epsilon_x$ is a
solution of \ref{ViscousB}.  In this case solutions are classical solutions, still there is  only one constant
$c(\epsilon) $ such  that  \ref{viscousHJ} allows a solution. Moreover solutions are unique modulo constants.

The solutions of the Hamilton-Jacobi equation are associated with the action of minimizing curves.
The derivatives of ($\phi $ ) are precisely the derivatives of these minimizing curves, which
can be interpreted as velocities within the hydrodynamic framework of models governed by the
Burgers equation.

Consider the viscous Hamilton Jacobi equation in $\T^d$
\begin{equation} \label{eq:HJv}
 -\epsilon\Delta\fui+\frac12 |D\fui|^2+V(x)=C(\epsilon)
\end{equation}
By employing the Hopf-Cole transformation $U=e^{-\fui/2\epsilon}$
solutions of the Hamilton-Jacobi equation are mapped to the ground
state of the operator
\[P_\epsilon=-2\epsilon^2\De+V(x)\]
We assume $\min V=0$, $V^{-1}(0)=\{x_1,\ldots,x_m\}$, with $D^2V(x_i)$ 
positive definite, $i=1,\ldots m$.

Let $P_j(\epsilon)$ be Dirichlet realization of $P_\epsilon$ on
$M_j=\T^d\entre\bigcup\limits_{i\ne j}B(x_i,\eta)$.
Let $c_j(\epsilon)$ the first eigenvalue of $P_j(\epsilon)$
\begin{Lemma}[ \cite{S} Theorem 4.1]
  If $V$ is in $C^{2n}$ then at each minimum point we have
$$c_j(\epsilon)= \epsilon(E_0 +E_1 \sqrt\epsilon+\ldots+ E_{2n-2}\epsilon^{(n-1)})+ O(\epsilon^{n+1/2})$$
\end{Lemma}
\begin{Theorem}\label{main}
   Suppose we have
  $c_j(\epsilon)=\epsilon(E_0+E_1\epsilon+\cdots+E_{r-1}\epsilon^{r-1}+a_j\epsilon^r)+O(\epsilon^{r+2})$ with
  $a_j>a_1$ for $j>1$.
  Let $\fui_\epsilon$ be the solution of the Hamilton Jacobi equation \eqref{eq:HJv}
such that $\fui_\epsilon(x_1)=0$, then $\lim\limits_{\epsilon\to 0}\fui_\epsilon=h(x,x_1)$.
\end{Theorem}
\section{Proof of the result}

As mentioned in \cite{S} after Theorem 4.1, the coefficients $E_i$ can
be found using the Rayleigh-Schr\"odinger method. To do so
set $\ep=\sqrt \epsilon$  and let $x=x_i+\ep z$
\[\cH_\ep=-2\De+\frac 12\lip A_iz,z\rip
  +\sum_{k\ge 1}\frac{\ep^k}{k!}D^kV(x_i)(z,\ldots,z)
  =\cH_0+\sum_{k\ge 1}\ep^k\cH_k\]
Let $\psi_k$, $k=0,1\ldots$ be the  eigenfunctions of the harmonic
oscillator $\cH_0$, $\cH_0 \psi_k\la_k\psi_k$
Let $E(\ep)=E_0+E_1\ep+\ldots$,
and look for the ground state $\psi(\ep)=\psi_0+\ep a_1\psi_1+\dots$,
\[\cH_\ep\psi(\ep)=E(\ep)\psi(\ep),\]
then we get a recursive formula
\[(\la_k-E_0)a_k\psi_k=-\sum_{j=1}^k(\cH_j-E_j)a_{k-j}\psi_{k-j}\]
Thus
\begin{align*}
 E_k&=\sum\limits_{j=1}^ka_{k-j}\lip \cH_j\psi_{k-j},\psi_0\rip\\
 (\la_k-E_0)a_k&=-\sum_{j=1}^k a_{k-j}\lip \cH_j\psi_{k-j},\psi_k\rip
\end{align*}
In dimension 1 we have 
\[\psi_k(x)=\frac 1{\sqrt{2^kk!}}\Big(\frac\om\pi\Big)^{1/4}H_k(\sqrt\om x)e^{-\om x^2/2}\]
  where $\om^2=V''(x_i)/2$ and $H_k$ are the Hermite polynomials. Thus
  \[\lip \cH_j\psi_{k-j},\psi_0\rip  = \frac 1{\sqrt{2^{k-j}(k-j)!}}\sqrt{\frac\om\pi}
      \int_{-\infty}^\infty H_{k-j}(\sqrt\om x)x^{j+2}e^{-\om  x^2}dx.\]
Since $H_k(-x)=(-1)^kH_k(x)$: if $k$ is odd so is
$H_{k-j}(\sqrt\om x)x^{j+2}$, then $\lip \cH_j\psi_{k-j},\psi_0\rip=0$
and thus $E_k=0$.

Assume now that the localized harmonic oscillators at all $x_j$ have the same lowest eigenvalue
$E_0$ and choose $I(\epsilon)=[\epsilon(E_0-\de_0), \epsilon(E_0+\de_0)]$ with $\de_0$ sufficiently small.
Then there is precisely one eigenvalue $c_j(\epsilon)\in I(\epsilon)$ for each $P_j(\epsilon)$ and
$c_j(\epsilon)=\epsilon(E_0+\cO(\epsilon))$;
let $\phi_j$ be the corresponding normalized eigenfunction.
Let $\te_j\in C_0^\infty(B(x_j,2\eta))$ with $\te_j=1$ on $\overline{B(x_j,\eta)}$ and put
$\chi_j=1-\sum\limits_{i\ne j}\te_i$, $\fui_j=\chi_j\phi_j$.

Let $h:\T^d\times \T^d\to\R$ be the Peierls barrier (Agmon metric), $S_0=\min\limits_{i\ne j}  h(x_j,x_i)$,
$d_j(x)=\min\limits_{i\ne j}  h(x_j,x_i)+h(x_i,x)$.  Let $D$ be the
$k\times k$ matrix with $D_{ii}=0$ and $D_{ij}=e^{-h(x_j,x_i)/2\epsilon}$ for $i\ne j$.

Let $F\subset L^2(\T^d)$ be the space associated with the eigenvalues of
$P$ in $I(\epsilon)$, and let $E\subset L^2(\T^d)$ be the space
spanned by $\fui_1,\ldots,\fui_m$. 
\begin{Theorem}[ \cite{DS} Chapter 6]
\item 
  There is an orthonormal basis
$v_1,\ldots,x_m$ of $F$ such that 
\[v_j-\fui_j=\cO(e^{-d_j(x)/2\epsilon}),\quad \]
and such that the
matrix of $P|_F$ is of the form
\[\diag(c_i)+(w_{ij})+\cO(D^2+D^3)\]
    \[w_{ij}=-\sqrt{\epsilon}\ f(\epsilon) D_{ij},\quad
      f(\epsilon)\sim f_0+\epsilon f_1+\cdots, f_0>0\]
  \end{Theorem}
 
  \begin{Lemma}[ \cite{DS} Chapter 6]
    Let $A,B$ symmetric $k\times k$ matrices with eigenvalues
    $\lam_1\le\cdots\le\lam_k$ and $\mu_1\le\cdots\le\mu_k$
    respectively, then $|\lam_j-\mu_j|\le\|A-B\|$.
  \end{Lemma}
  \begin{Proposition}
     Suppose we have
  $c_j(\epsilon)=\epsilon(E_0+E_1\epsilon+\cdots+E_{r-1}\epsilon^{r-1}+a_j\epsilon^r)+O(\epsilon^{r+2})$ with
  $a_j>a_1$ for $j>1$.
     Let $U_\epsilon$ be an eigenfunction for the smallest eigenvalue $C(\epsilon)$ of
     $P$, then \[\lim_{\epsilon\to 0}2\epsilon\log\frac{U_\epsilon(x_1)}{U_\epsilon(x_i)}=h(x_i,x_1)\]
  \end{Proposition}
  \begin{proof}
      \[U_\epsilon=b_1(\epsilon)v_1+\cdots+b_k(\epsilon)v_k\]
  where $(b_1,\cdots,b_k)$ is a solution of the system
\[\begin{matrix}
    w_{21}b_1+&(c_2(\epsilon)-C(\epsilon))b_2&+&w_{23}b_3&+\cdots+&w_{2k}b_k&=\cO(D^2+D^3)\\
    w_{31}b_1+&w_{32}b_2&+&(c_3(\epsilon)-C(\epsilon))b_3&+\cdots+&w_{1k}b_k&=\cO(D^2+D^3)\\
   .&.&.&.&.&.&.\\
    w_{k1}b_1+&w_{k2}b_2&+&w_{k3}b_3&+\cdots+&(c_k(\epsilon)-C(\epsilon))b_k &=\cO(D^2+D^3)
  \end{matrix}\]
Thus
\[b_i=\frac{-w_{i1}b_1}{c_i(\epsilon)-c_1(\epsilon)}(1+o(1))=\frac{\sqrt{\epsilon}\ f(\epsilon) e^{-h(x_i,x_1)/2\epsilon}b_1}{(a_j-a_1)\epsilon^{r+1}}(1+o(1)\]
$U_\epsilon(x_i)=b_i(\epsilon)v_i(x_i)+\cO(e^{-d_i(x)/2\epsilon})=b_i(\epsilon)\phi_i(x_i)(1+o(1))$.
\[\lim_{\epsilon\to 0}\epsilon\log\frac{U_\epsilon(x_1)}{U_\epsilon(x_i)}=\lim_{\epsilon\to 0}\epsilon\log\frac{b_1(\epsilon)}{b_i(\epsilon)}=h(x_i,x_1).\]
\end{proof}

\begin{proof}[Proof of Theorem \ref{main}]
  Let $U_\epsilon(x)=e^{-\fui_\epsilon(x)/2\epsilon}$, then $\lim\limits_{\epsilon\to  0}\fui_\epsilon(x_i)=h(x_i,x_1)$.
Thus, if $\phi$  is any limit of a sequence of $\fui_h$'s  then
$\phi(x_i)=h(x_i,x_1)$. Since $\phi$ is a solution of
\[\frac12 |D\phi|^2+V(x)=0\]
we have $\phi(x)=\min_i h(x_i,x_1)+h(x_i,x)=h(x,x_1)$.
\end{proof}

\end{document}